\documentclass[11pt]{article}
\usepackage[T1]{fontenc}
\usepackage{lmodern,amsmath,amssymb,amsthm}
\usepackage[margin=1in]{geometry}
\usepackage{microtype}
\usepackage[hidelinks]{hyperref}
\usepackage{booktabs,tabularx}

\newtheorem{theorem}{Theorem}
\newtheorem{corollary}[theorem]{Corollary}
\newtheorem{proposition}[theorem]{Proposition}
\newtheorem{lemma}[theorem]{Lemma}
\theoremstyle{definition}

\newtheorem{conjecture}{Conjecture}
\theoremstyle{plain}
\newcommand{\R}{\mathbb R}
\newcommand{\Sch}{\mathcal S}
\newcommand{\BL}{\mathcal B}
\newcommand{\Ac}{\mathcal A}
\newcommand{\norm}[1]{\lVert#1\rVert}
\newcommand{\dd}{\,\mathrm d}
\DeclareMathOperator{\supp}{supp}

\newcommand{\Addresses}{%
  \par\bigskip
  \noindent\begin{minipage}{\linewidth}
    \footnotesize\raggedright
   
    \textsc{Zhiqiang Xu}\par
    State Key Laboratory of Mathematical Sciences, Academy of Mathematics
    and Systems Science, Chinese Academy of Sciences, Beijing 100190, China\par
    School of Mathematical Sciences, University of Chinese Academy of Sciences,
    Beijing 100049, China\par
    \textit{E-mail address}: \href{mailto:xuzq@lsec.cc.ac.cn}{\texttt{xuzq@lsec.cc.ac.cn}}
  \end{minipage}\par
}

\title{Regularity and sharp constants in the Fourier sign uncertainty principle}
\author{ Zhiqiang Xu}

\date{}

\begin{document}
\maketitle
\begin{abstract}
The Fourier sign uncertainty principle quantifies the extent to
which the sign changes of a function and its Fourier transform
can be simultaneously confined near the origin. A fundamental
question is whether imposing additional regularity on the
admissible functions affects the sharp constants in this
principle. We show that these constants remain unchanged
even upon restriction to bandlimited Schwartz functions,
thereby proving the regularity conjecture of Gon\c{c}alves,
Oliveira e Silva, and Ramos in every dimension and for both
Fourier signs. As a consequence, we also resolve in arbitrary
dimensions the original Schwartz regularity question of
Bourgain, Clozel, and Kahane for Fourier-invariant functions.
As an application, we combine our regularity results with
the sharp Fourier bound for planar circle packing to prove
that \(A_-(2)=(4/3)^{1/4}\), confirming a conjecture recorded
by Cohn and Gon\c{c}alves. Moreover, the minimum is attained
by a radial Schwartz Fourier eigenfunction.

Our results provide a general framework for determining sharp
sign uncertainty constants through Schwartz approximation and
Poisson summation, without assuming the existence of Schwartz
extremizers.
\end{abstract}

\section{Introduction}

\subsection{The sign uncertainty principle}

Motivated by questions concerning the zeta functions of number fields,
Bourgain, Clozel, and Kahane \cite{BCK} established a sign uncertainty
principle for the Fourier transform. Let \(f\) be a nonzero real-valued
even function on \(\R^d\) such that both \(f\) and \(\widehat f\) are
integrable and nonpositive at the origin. If each is nonnegative outside
a ball centered at the origin, then the product of the two radii is
bounded below by a positive constant depending only on the dimension.

To formulate this uncertainty principle precisely, we first introduce
some notation.
Fix an integer \(d\ge1\). We use Lebesgue measure on \(\R^d\), write
\(|x|\) for the Euclidean norm and \(x\cdot\xi\) for the Euclidean
inner product, and set \(\norm{f}_1=\int_{\R^d}|f(x)|\dd x\).
For \(f\in L^1(\R^d)\) we normalize the Fourier transform by
\[
 \widehat f(\xi)=\int_{\R^d}f(x)e^{-2\pi i x\cdot\xi}\dd x,
 \qquad \xi\in\R^d.
\]
Whenever \(f,\widehat f\in L^1(\R^d)\), we use their continuous
representatives given by Fourier inversion. Under this assumption,
if \(f\) is real and even, then so is \(\widehat f\).

A continuous real function \(v\) is \emph{eventually nonnegative} if
it is nonnegative outside some ball centered at the origin. Its
\emph{last negative radius} is
\[
 r(v)=\inf\{a\ge0 : v(x)\ge0\text{ for every }|x|\ge a\}.
\]
By continuity, \(v(x)\ge0\) also when \(|x|=r(v)\).

To treat both signs together, let \(s\in\{+1,-1\}\) and denote by
\(\Ac_s(d)\) the class of nonzero continuous real even functions \(f\)
on \(\R^d\) such that
\[
 \begin{gathered}
 f,\widehat f\in L^1(\R^d),\qquad s\cdot f(0)\le0,\qquad \widehat f(0)\le0,\\
 f\text{ and }s\cdot \widehat f\text{ are eventually nonnegative}.
 \end{gathered}
\]
We abbreviate the subscripts \(+1\) and \(-1\) to \(+\) and \(-\).
The case \(s=+1\) corresponds to the original sign uncertainty
principle of Bourgain, Clozel, and Kahane \cite{BCK}. The case
\(s=-1\) corresponds to the complementary sign uncertainty principle
introduced by Cohn and Gon\c{c}alves \cite[p.~803]{CG}, in which
\(f(0)\ge0\) and \(\widehat f\) is eventually nonpositive.

A dilation of \(f\) scales \(r(f)\) and \(r(s\cdot \widehat f)\) by
reciprocal factors, leaving their geometric mean unchanged. Following
Cohn and Gon\c{c}alves \cite{CG}, we define
\[
 A_s(d)=\inf_{f\in\Ac_s(d)}\sqrt{r(f)\,r(s\cdot \widehat f)}.
\]
For a class \(\mathcal X\) of functions on \(\R^d\), we write
\[
 A_s^{\mathcal X}(d)=\inf_{f\in\Ac_s(d)\cap\mathcal X}
                         \sqrt{r(f)\,r(s\cdot \widehat f)}
\]
for the corresponding infimum over the restricted class.

\subsection{Research problems}

The present paper addresses two closely related aspects of the
sign uncertainty principle, namely, the effect of regularity
restrictions on the optimal constants and the determination of
their exact values in specific dimensions.

\medskip
\noindent
\emph{The Schwartz regularity question of Bourgain, Clozel,
and Kahane.}
In their original work on the sign uncertainty principle,
Bourgain, Clozel, and Kahane
\cite[p.~1218, following (1.1)]{BCK} raised the question of
whether restricting the admissible functions to the Schwartz
class changes the optimal constant in dimension one.

Recall that the Schwartz space \(\Sch(\R^d)\) consists of
all smooth functions \(f\) satisfying
\[
 \sup_{x\in\R^d}(1+|x|)^m|\partial^\alpha f(x)|<\infty
\]
for every nonnegative integer \(m\) and every multi-index
\(\alpha=(\alpha_1,\ldots,\alpha_d)\) of nonnegative integers,
where
\(
 \partial^\alpha
 =\partial_{x_1}^{\alpha_1}\cdots\partial_{x_d}^{\alpha_d}.
\)

To describe their question in its original formulation, let
\(\mathcal E_d\) denote the class of nonzero continuous
real-valued radial functions \(f\in L^1(\R^d)\) satisfying
\[
 \widehat f=f,\qquad f(0)=0,\qquad
 f\text{ is eventually nonnegative}.
\]
Here a function \(f\) is radial if \(f(x)\) depends only on
\(|x|\), which in dimension one is equivalent to evenness.
Following Bourgain, Clozel, and Kahane
\cite[(3.4) and p.~1226]{BCK}, we define
\[
 B_d=\inf_{f\in\mathcal E_d}r(f)^2,\qquad
 \mathcal B_d
 =\inf_{f\in\mathcal E_d\cap\Sch(\R^d)}r(f)^2.
\]

In this notation, the original question of Bourgain, Clozel,
and Kahane amounts to asking whether \(B_1=\mathcal B_1\).
This question was answered affirmatively by Gon\c{c}alves,
Oliveira e Silva, and Ramos \cite[Theorem~1]{GOR}.
In higher dimensions, Bourgain, Clozel, and Kahane
\cite[Theorem~3.2]{BCK} established the two-sided estimate
\[
                    B_d\le\mathcal B_d\le 2B_d.
\]
It is therefore natural to extend their original question
to arbitrary dimensions.

\medskip
\noindent
\textbf{Question I.}
Does the equality
\[
                         B_d=\mathcal B_d
\]
hold for every integer \(d\ge1\)?

\medskip
\noindent
\emph{The regularity conjecture of Gon\c{c}alves,
Oliveira e Silva, and Ramos.}
The connection between Question~I and the optimal constants
\(A_s(d)\) is provided by Fourier eigenfunctions.
Indeed, Cohn and Gon\c{c}alves \cite[Theorem~1.4]{CG}
showed that, for each sign \(s\in \{1,-1\}\), there exists a radial
function \(f\in\Ac_s(d)\) satisfying
\[
          \widehat f=sf,\qquad f(0)=0,\qquad r(f)=A_s(d).
\]
For \(s=+1\), such an extremizer belongs to \(\mathcal E_d\),
which gives \(B_d\le A_+(d)^2\). Conversely, every
\(f\in\mathcal E_d\) belongs to \(\Ac_+(d)\) and satisfies
\(r(f)=r(\widehat f)\), so that \(A_+(d)^2\le B_d\).
Consequently,
\[
                         B_d=A_+(d)^2.
\]

Gon\c{c}alves, Oliveira e Silva, and Ramos \cite{GOR}
considered a more general regularity problem that encompasses
both Fourier signs and includes an additional restriction
to bandlimited functions.

Recall that an integrable function \(f\) is \emph{bandlimited}
if \(\supp\widehat f\) is compact, where the support of a
continuous function is the closure of its nonzero set.
We denote the class of bandlimited functions on \(\R^d\)
by \(\BL(\R^d)\). In superscripts, we abbreviate
\(\BL(\R^d)\) and \(\Sch(\R^d)\) to \(\BL\) and \(\Sch\),
respectively. In particular, the superscript \(\BL\) in
\(A_s^{\BL}(d)\) denotes a function class, whereas
\(\mathcal B_d\) denotes the optimal constant defined above.

Gon\c{c}alves, Oliveira e Silva, and Ramos conjectured that
neither of these two regularity restrictions changes the
optimal constant, regardless of the dimension or the
Fourier sign.

\begin{conjecture}[{\cite[Conjecture~1]{GOR}}]
\label{conj:gor}
For every integer \(d\ge1\) and each \(s\in\{+1,-1\}\),
\[
                 A_s(d)=A_s^{\BL}(d)=A_s^{\Sch}(d).
\]
\end{conjecture}

Conjecture~\ref{conj:gor} concerns the regularity of
minimizing sequences. Even if these equalities hold, it
remains a separate question whether the infimum is attained
by a Schwartz function in a given dimension
\cite[p.~3]{Edwin}.

\medskip
\noindent
\emph{The exact value of the planar negative-sign constant.}
A further fundamental problem is to determine the exact
values of the optimal constants \(A_s(d)\). In connection
with the linear programming bound for sphere packing,
Cohn and Gon\c{c}alves \cite[Problem~1.3]{CG} asked for
the smallest possible value of \(r(f)\) among all nonzero
real-valued functions \(f\in L^1(\R^d)\) satisfying
\[
 \widehat f=-f,\qquad f(0)=0,\qquad
 f\text{ is eventually nonnegative}.
\]
By their Theorem~1.4, this minimum coincides with \(A_-(d)\).

Of particular interest is the planar case, in which the
conjectured optimal radius is the length of a shortest
nonzero vector of the triangular lattice of covolume one.
Cohn and Gon\c{c}alves
\cite[p.~803, immediately after Problem~1.3]{CG}
recorded the following conjecture.

\begin{conjecture}[The planar negative-sign constant]
\label{conj:planar}
In dimension two,
\[
                  A_-(2)=\left(\frac{4}{3}\right)^{1/4}.
\]
\end{conjecture}

The planar problem is closely related to the regularity
questions discussed above. In particular, the availability
of Schwartz Fourier eigenfunctions that are strictly positive
beyond any prescribed radius larger than \(A_-(2)\) allows
one to apply Poisson summation on the triangular lattice
to obtain the conjectured lower bound.

In this paper, we answer Question~I affirmatively and prove
Conjecture~\ref{conj:gor} in every dimension and for both
Fourier signs. As an application of our regularity results,
combined with the sharp Fourier bound for planar circle
packing \cite{OpenAI}, we also prove
Conjecture~\ref{conj:planar} and show that the minimum is
attained by a radial Schwartz Fourier eigenfunction.

Table~\ref{tab:notation} collects the notation for the two formulations.
In particular, \(A_s(d)\) and \(A_s^{\mathcal X}(d)\) are defined using
the geometric mean of two radii, while \(B_d\) and \(\mathcal B_d\)
are defined using the square of a single radius.

\begin{table}[!ht]
\centering
\setlength{\abovecaptionskip}{2pt}
\setlength{\belowcaptionskip}{5pt}
\caption{Notation for the sign uncertainty principle.}
\label{tab:notation}
\small
\renewcommand{\arraystretch}{1.39}
\begin{tabularx}{\linewidth}{@{}l@{\hspace{1.5em}}>{\raggedright\arraybackslash}X@{}}
\toprule
\textbf{Symbol} & \textbf{Definition} \\
\midrule
\(v_+,\ v_-\) &
The positive and negative parts of \(v\), given by \(v_\pm(x)=\max\{\pm v(x),0\}\).\\
\(r(v)\) &
The last negative radius \(\inf\{a\ge0:v(x)\ge0
\text{ for all }|x|\ge a\}\).\\
\(\Sch(\R^d)\) &
Schwartz functions.\\
\(C_c^\infty(\R^d)\) &
Smooth functions with compact support.\\
\(\BL(\R^d)\) &
Bandlimited functions, i.e., \(f\in L^1(\R^d)\) such that \(\supp\widehat f\) is compact.\\
\(\Ac_s(d)\) &
Nonzero continuous real-valued even functions \(f\) with
\(f,\widehat f\in L^1(\R^d)\), \(sf(0)\le0\), and
\(\widehat f(0)\le0\), such that \(f\) and \(s\widehat f\)
are eventually nonnegative.\\
\(\mathcal E_d\) &
Radial \(f\in\Ac_+(d)\) satisfying \(\widehat f=f\) and \(f(0)=0\).\\
\midrule
\(A_s(d)\) &
The infimum of \(\sqrt{r(f)\,r(s\widehat f)}\) over \(f\in\Ac_s(d)\).\\
\(A_s^{\mathcal X}(d)\) &
The infimum defining \(A_s(d)\) with \(f\) restricted to \(\Ac_s(d)\cap\mathcal X\).\\
\(B_d\) &
The infimum of \(r(f)^2\) over \(f\in\mathcal E_d\).\\
\(\mathcal B_d\) &
The infimum of \(r(f)^2\) over \(f\in\mathcal E_d\cap\Sch(\R^d)\).\\
\bottomrule
\end{tabularx}
\end{table}

\subsection{Our contribution}

Our main result settles Conjecture~\ref{conj:gor} in every dimension
and for both signs. In fact, we prove a stronger statement. The
optimal constant remains unchanged even if we require the admissible
functions to be both bandlimited and Schwartz. Moreover, we can impose
strict sign inequalities at the origin while requiring both exterior
sign conditions to hold beyond any prescribed radius \(R>A_s(d)\).

The two regularity requirements admit a simple characterization
in terms of the Fourier transform. Indeed, bandlimitation means that
the Fourier transform has compact support, while the Fourier transform
maps the Schwartz space onto itself. Since every smooth, compactly
supported function belongs to the Schwartz space, requiring
\(F\in\BL(\R^d)\cap\Sch(\R^d)\) is equivalent to requiring
\(\widehat F\in C_c^\infty(\R^d)\), where \(C_c^\infty(\R^d)\)
denotes the space of smooth, compactly supported functions.
We use this characterization to state the constructive part of
our main theorem.

\begin{theorem}\label{thm:main}
For every integer \(d\ge1\) and each \(s\in\{+1,-1\}\),
\[
 A_s(d)=A_s^{\BL}(d)=A_s^{\Sch}(d)=A_s^{\BL\cap\Sch}(d).
\]
More precisely, for every \(R>A_s(d)\), there exists a radial
function \(F\in\Ac_s(d)\) with
\(\widehat F\in C_c^\infty(\R^d)\) such that
\[
 sF(0)<0,\qquad \widehat F(0)<0,
\]
and
\[
 F(x)\ge0,\qquad s\widehat F(x)\ge0
 \qquad\text{for all } |x|\ge R.
\]
\end{theorem}


As a consequence of Theorem~\ref{thm:main}, we give an affirmative
answer to the question of Bourgain, Clozel, and Kahane in every
dimension. More precisely, the optimal constant in their original
formulation remains unchanged upon restriction to the Schwartz
class. We obtain a stronger conclusion for both signs \(s\):
for every \(R>A_s(d)\), one can find a radial Schwartz Fourier
eigenfunction with eigenvalue \(s\) that vanishes at the origin
and is strictly positive for \(|x|\ge R\).

The key idea is to project the function constructed in
Theorem~\ref{thm:main} onto the desired Fourier eigenspace and
then exploit the strict sign inequalities at the origin to
enforce the vanishing condition within the same eigenspace.

\begin{corollary}
\label{cor:bck}
For every integer \(d\ge1\),
\[
                  B_d=\mathcal B_d=A_+(d)^2.
\]
More generally, for either sign \(s\in\{-1,1\}\) and every
\(R>A_s(d)\), there exists a real-valued radial function
\(g\in\Sch(\R^d)\) such that
\[
 \widehat g=s g,\qquad g(0)=0,\qquad g(x)>0\quad (|x|\ge R).
\]
\end{corollary}

\begin{proof}
It suffices to prove the second assertion. Indeed, taking \(s=+1\)
gives a function \(g\in\mathcal E_d\cap\Sch(\R^d)\) with
\(r(g)\le R\). Consequently,
\[
 A_+(d)^2=B_d\le\mathcal B_d\le R^2.
\]
Since this holds for every \(R>A_+(d)\), the first assertion follows.

Fix \(s\in\{-1,1\}\) and \(R>A_s(d)\). Our construction consists
of two steps. We first project the function furnished by
Theorem~\ref{thm:main} onto the Fourier eigenspace corresponding
to \(s\). We then correct its value at the origin by adding a
suitable function in the same eigenspace. This correction will
also ensure strict positivity outside the ball of radius \(R\).

Let \(F\) be the function given by Theorem~\ref{thm:main} and set
\[
 H_s=\frac{F+s\widehat F}{2}.
\]
Since \(F\) is real-valued, radial, and Schwartz, the same is
true of \(H_s\). Fourier inversion and the evenness of \(F\) give
\(\widehat{H_s}=sH_s\). Moreover, the sign conditions in
Theorem~\ref{thm:main} imply that
\[
 sH_s(0)=\frac{sF(0)+\widehat F(0)}{2}<0,
 \qquad H_s(x)\ge0\quad (|x|\ge R).
\]

We claim that there exists a real-valued radial function
\(K_s\in\Sch(\R^d)\) satisfying
\[
 \widehat{K_s}=sK_s,\qquad sK_s(0)>0,\qquad
 K_s(x)>0\quad (|x|\ge R).
\]
Assuming this claim, define
\[
 g=H_s-\frac{H_s(0)}{K_s(0)}K_s.
\]
By construction, \(g(0)=0\) and \(\widehat g=sg\).
Since \(H_s(0)\) and \(K_s(0)\) have opposite signs, the coefficient
of \(K_s\) is strictly positive. It follows that \(g(x)>0\)
whenever \(|x|\ge R\), as required.

It remains to construct \(K_s\). For \(s=+1\), the Fourier-invariant
Gaussian
\[
 K_+(x)=e^{-\pi|x|^2}
\]
satisfies all the required conditions.

For \(s=-1\), consider the difference of two Gaussians
\[
 K_-(x)=a^{-d/2}e^{-\pi|x|^2/a}-e^{-\pi a|x|^2},
 \qquad a>1.
\]
The Fourier transform interchanges the two Gaussian terms, so
\[
 \widehat{K_-}=-K_-,
 \qquad K_-(0)=a^{-d/2}-1<0.
\]
To verify the exterior sign condition, write
\[
 K_-(x)=a^{-d/2}e^{-\pi|x|^2/a}
 \left(1-a^{d/2}e^{-\pi(a-a^{-1})|x|^2}\right).
\]
Since \(R>0\), exponential decay dominates polynomial growth in
\(a\), and we may choose \(a>1\) sufficiently large that
\[
 a^{d/2}e^{-\pi(a-a^{-1})R^2}<1.
\]
For this choice of \(a\), we have \(K_-(x)>0\) whenever
\(|x|\ge R\). This proves the claim and completes the proof.
\end{proof}

Cohn and Gon\c{c}alves \cite[Problem~1.3]{CG} asked for the
smallest possible value of \(r(g)\) among all nonzero real-valued
functions \(g\in L^1(\R^d)\) satisfying
\[
 \widehat g=-g,\qquad g(0)=0,\qquad
 g\text{ is eventually nonnegative}.
\]
By their Theorem~1.4, this minimum coincides with \(A_-(d)\).
In dimension two, Cohn and Gon\c{c}alves
\cite[p.~803, immediately after Problem~1.3]{CG} recorded the
conjecture that the optimal value is \((4/3)^{1/4}\).

As an application of Corollary~\ref{cor:bck}, we determine
the exact value of the planar negative-sign constant, thereby
confirming Conjecture~\ref{conj:planar}. Moreover, we show
that the optimal constant is attained by a radial Schwartz
Fourier eigenfunction.

The proof combines the strict positivity furnished by
Corollary~\ref{cor:bck} with Poisson summation on the
triangular lattice and the sharp Fourier bound for planar
circle packing \cite[Theorem~1.1]{OpenAI}.

\begin{corollary}[The planar negative-sign constant]
\label{cor:planar}
In dimension two,
\[
                  A_-(2)=\left(\frac{4}{3}\right)^{1/4}.
\]
Moreover, the minimum is attained by a real-valued radial
function \(h\in\Sch(\R^2)\) satisfying
\(\widehat h=-h\) and \(h(0)=0\).
\end{corollary}

\begin{proof}
Set \(\rho=(4/3)^{1/4}\). We establish the lower and upper bounds
separately. The key observation for the lower bound is that Poisson
summation forces every radial Schwartz function \(g\) satisfying
\(\widehat g=-g\) to have zero sum over the triangular lattice of
covolume one. If \(A_-(2)<\rho\), however,
Corollary~\ref{cor:bck} would yield such a function whose sum over
this lattice is strictly positive. For the upper bound, we construct
an admissible Fourier eigenfunction with last negative radius at
most \(\rho\) from the sharp auxiliary function for planar circle
packing.

\medskip
\noindent
\emph{Lower bound.}
Following the observation of Cohn and Gon\c{c}alves
\cite[p.~809, after Conjecture~2.5]{CG}, consider the triangular
lattice \(\Lambda\) generated by
\[
 a=\rho(1,0),\qquad b=\rho(1/2,\sqrt3/2).
\]
We first note two properties of this lattice. Its shortest nonzero
vectors have length \(\rho\), and its dual lattice \(\Lambda^*\)
is a rotation of \(\Lambda\). Indeed, the first property follows
from
\[
 |ma+nb|^2=\rho^2(m^2+mn+n^2),
 \qquad m,n\in\mathbb Z.
\]
For the second, observe that the covolume of \(\Lambda\) is
\[
 \det(a,b)=\rho^2\frac{\sqrt3}{2}=1.
\]
If \(J\) denotes counterclockwise rotation through \(\pi/2\),
then the basis dual to \((a,b)\) is \((-Jb,Ja)\). Consequently,
\(\Lambda^*=J\Lambda\).

Now let \(g\in\Sch(\R^2)\) be any radial function satisfying
\(\widehat g=-g\). By Poisson summation, the Fourier eigenvalue
equation, and radiality, we have
\[
 \sum_{v\in\Lambda}g(v)
 =\sum_{\xi\in\Lambda^*}\widehat g(\xi)
 =-\sum_{v\in\Lambda}g(Jv)
 =-\sum_{v\in\Lambda}g(v).
\]
It follows that
\[
                    \sum_{v\in\Lambda}g(v)=0.
\]

Suppose, for a contradiction, that \(A_-(2)<\rho\).
Applying Corollary~\ref{cor:bck} with \(s=-1\) and \(R=\rho\),
we obtain a radial Schwartz function \(g\) satisfying
\[
 \widehat g=-g,\qquad g(0)=0,\qquad
 g(x)>0\quad (|x|\ge\rho).
\]
Since every nonzero vector of \(\Lambda\) has length at least
\(\rho\), we obtain
\[
 \sum_{v\in\Lambda}g(v)
 =\sum_{v\in\Lambda\setminus\{0\}}g(v)>0,
\]
contradicting the preceding identity. Hence \(A_-(2)\ge\rho\).

\medskip
\noindent
\emph{Upper bound.}
We use the construction relating sphere packing to Fourier
eigenfunctions described in \cite[p.~803]{CG}.
By \cite[Theorem~1.1]{OpenAI}, there exists a real-valued radial
function \(f\in\Sch(\R^2)\) satisfying
\[
 f(0)=\frac{2}{\sqrt3},\qquad \widehat f(0)=1,\qquad
 \widehat f\ge0,\qquad f(x)\le0\quad (|x|\ge1).
\]

Our aim is to rescale \(f\) so that the resulting function and
its Fourier transform agree at the origin. Their difference will
then be a Fourier eigenfunction with eigenvalue \(-1\) that
vanishes at the origin.

To this end, set
\[
 u(x)=\rho^{-2}f(x/\rho).
\]
The Fourier scaling formula gives
\(
 \widehat u(\xi)=\widehat f(\rho\xi).
\)
Since \(\rho^2=2/\sqrt3\), we have
\[
 u(0)=\widehat u(0)=1,\qquad
 \widehat u\ge0,\qquad u(x)\le0\quad (|x|\ge\rho).
\]
Define
\(
                         h:=\widehat u-u.
\)
Clearly, \(h\) is a real-valued radial Schwartz function with
\(h(0)=0\). Fourier inversion and the evenness of \(u\) give
\(
 \widehat h=u-\widehat u=-h.
\)
Moreover, the sign conditions on \(u\) and \(\widehat u\) imply
that
\[
                  h(x)\ge0\qquad (|x|\ge\rho).
\]

It remains to verify that \(h\) is not identically zero.
Otherwise, \(u=\widehat u\), and the opposite sign conditions
on \(u\) and \(\widehat u\) would force both functions to vanish
for \(|x|\ge\rho\). Since \(u\) would then have compact support,
its Fourier transform would be real analytic and hence identically
zero, contradicting \(\widehat u(0)=1\).

Thus \(h\in\Ac_-(2)\cap\Sch(\R^2)\). Since
\(-\widehat h=h\), the definition of \(A_-(2)\), together with
the lower bound established above, yields
\[
                  \rho\le A_-(2)\le r(h)\le\rho.
\]
Consequently, \(A_-(2)=r(h)=\rho\), which proves both assertions.
\end{proof}

\subsection{Related work}

Bourgain, Clozel, and Kahane \cite{BCK} introduced the sign
uncertainty principle in connection with the study of real zeros
of Dedekind zeta functions. They showed that the original
optimization problem can be reduced to one over radial
Fourier-invariant functions vanishing at the origin
\cite[(3.4)]{BCK}. They also established the first general
bounds for the optimal constant, which, in our notation, take
the form
\[
 \sqrt{\frac{d}{2\pi e}}
 \le A_+(d)
 \le \sqrt{\frac{d+2}{2\pi}}.
\]
In particular, these estimates determine the order of growth
of \(A_+(d)\) as \(d\to\infty\)
\cite[Theorems~3.1 and~3.2]{BCK}.
They also initiated the study of the effect of restricting
the admissible functions to the Schwartz class, a question
that is central to the present paper.

A major breakthrough was achieved by Cohn and Gon\c{c}alves
\cite[Theorem~1.2]{CG}, who determined the exact value of
the positive-sign constant in dimension twelve:
\(
                         A_+(12)=\sqrt{2}.
\)
Using modular forms, they constructed an explicit radial
Schwartz extremizer and established a matching lower bound
through a Poisson-type summation formula. In particular,
their construction yields
\(A_+^{\Sch}(12)=A_+(12)\).
They also introduced the complementary negative-sign
uncertainty principle and established the existence of
radial Fourier eigenfunction extremizers for both signs
in every dimension \cite[Theorem~1.4]{CG}.

Further progress on the regularity problem was made by
Gon\c{c}alves, Oliveira e Silva, and Ramos
\cite[Theorem~1]{GOR}, who resolved the original question
of Bourgain, Clozel, and Kahane on the line by proving that
\(
 A_+(1)=A_+^{\BL}(1)=A_+^{\Sch}(1).
\)
In higher dimensions, they obtained the quantitative estimate
\(
 A_+^{\Sch}(d)\leq (2-\delta_d)A_+(d),
\)
where \(\delta_d\in(0,1)\) depends only on \(d\)
\cite[(1.6)]{GOR}. 

More recently, OpenAI
\cite[Chapter~1, Theorem~1.2]{OpenAIAsymptotics}
determined the precise leading-order asymptotics of both
sign uncertainty constants, proving that
\[
 \lim_{d\to\infty}\frac{A_+(d)}{\sqrt d}
 =
 \lim_{d\to\infty}\frac{A_-(d)}{\sqrt d}
 =\frac{1}{\pi}.
\]
This confirms Conjecture~1.5 of Cohn and Gon\c{c}alves
\cite{CG} and identifies the common limiting value.
Interestingly, although the two constants have the same
leading-order asymptotics, they satisfy the strict inequality
\(
                       A_+(d)<A_-(d)
\)
in every dimension
\cite[Chapter~1, Proposition~A.1]{OpenAIAsymptotics}.

\section{Proof of the main theorem}
We begin by recalling the following existence result of Cohn
and Gon\c{c}alves, which provides the starting point for our
approximation argument.

\begin{theorem}[Cohn and Gon\c{c}alves
{\cite[Theorem~1.4]{CG}}]\label{thm:CG}
For every integer \(d\ge1\) and each \(s\in\{+1,-1\}\),
we have \(0<A_s(d)<\infty\). Moreover, there exists a radial
function \(f\in\Ac_s(d)\) such that
\[
 \widehat f=sf,\qquad f(0)=0,\qquad r(f)=A_s(d).
\]
\end{theorem}

Theorem~\ref{thm:CG} guarantees the existence of a radial
Fourier eigenfunction attaining the optimal constant \(A_s(d)\)
in the integrable class. It leaves open, however, whether the
same infimum can be approached by bandlimited Schwartz functions.
To answer this question, we establish an approximation result
that preserves both exterior sign conditions up to an arbitrarily
small increase in the sign radii.

To prove Theorem~\ref{thm:main}, it therefore suffices to
approximate such an extremizer by bandlimited Schwartz functions
while allowing an arbitrarily small increase in both sign radii.
We establish a more general approximation result that applies
to every radial Fourier eigenfunction in \(\Ac_s(d)\) and
provides simultaneous \(L^1\)-approximation of the function
and its Fourier transform.

An important feature of our approximation is that the
approximating function need not retain the Fourier eigenfunction
property. Indeed, a nonzero Fourier eigenfunction cannot be
bandlimited. We instead impose the required sign conditions
on the approximating function and its Fourier transform
separately.

\begin{proposition}\label{prop:approx}
Let \(d\ge1\) be an integer and let \(s\in\{+1,-1\}\).
Suppose that \(f\in\Ac_s(d)\) is radial and satisfies
\(\widehat f=sf\). Then, for every \(R>r(f)\) and every
\(\varepsilon>0\), there exists a radial function
\(F\in\Ac_s(d)\) with
\(\widehat F\in C_c^\infty(\R^d)\) such that
\[
 sF(0)<0,\qquad \widehat F(0)<0,
\]
\[
 F(x)\ge0,\qquad s\widehat F(x)\ge0
 \qquad\text{for all } |x|\ge R,
\]
and
\[
 \norm{F-f}_1+\norm{\widehat F-\widehat f}_1<\varepsilon.
\]
\end{proposition}

We first deduce Theorem~\ref{thm:main} from
Proposition~\ref{prop:approx} and then turn to the proof
of the proposition.

\begin{proof}[Proof of Theorem~\ref{thm:main}]
Fix an integer \(d\ge1\) and a sign \(s\in\{+1,-1\}\).
Let \(f\) be a radial extremizer given by
Theorem~\ref{thm:CG}. Since \(r(f)=A_s(d)\),
Proposition~\ref{prop:approx} applies to \(f\) for every
\(R>A_s(d)\).

Let \(R>A_s(d)\) be arbitrary. Applying
Proposition~\ref{prop:approx} to \(f\) yields a radial
function \(F\in\Ac_s(d)\) satisfying all the conditions
in the constructive part of Theorem~\ref{thm:main}.

Since \(\widehat F\in C_c^\infty(\R^d)\), we have
\(F\in\BL(\R^d)\cap\Sch(\R^d)\). Moreover, the exterior
sign conditions give
\[
 r(F)\le R,\qquad r(s\widehat F)\le R.
\]
Consequently,
\[
 A_s^{\BL\cap\Sch}(d)
 \le \sqrt{r(F)r(s\widehat F)}
 \le R.
\]
Since \(R>A_s(d)\) was arbitrary, it follows that
\[
 A_s^{\BL\cap\Sch}(d)\le A_s(d).
\]
On the other hand, the inclusions of the admissible classes
give
\[
 \begin{aligned}
 A_s(d)&\le A_s^{\BL}(d)
        \le A_s^{\BL\cap\Sch}(d),\\
 A_s(d)&\le A_s^{\Sch}(d)
        \le A_s^{\BL\cap\Sch}(d).
 \end{aligned}
\]
Combining these inequalities yields
\[
 A_s(d)=A_s^{\BL}(d)=A_s^{\Sch}(d)
       =A_s^{\BL\cap\Sch}(d),
\]
as claimed.
\end{proof}

\section{Proof of Proposition~\ref{prop:approx}}

The main difficulty is to preserve the exterior sign condition
in the spatial variable when cutting off the Fourier transform.
A frequency cutoff acts by convolution in space. Even though the
negative part of the function has compact support, its contribution
to the convolution may extend to arbitrarily large radii.
To control this contribution, we first perturb the given eigenfunction
so that it has a positive lower bound that decays only polynomially.
The following lemma, proved in the final section, provides the required
perturbation.

\begin{lemma}\label{lem:tail}
Let \(f\in\Ac_s(d)\) be radial and satisfy \(\widehat f=sf\).
For every \(L>r(f)\) and every \(\gamma>0\), there exists a
real-valued continuous radial function \(u\in L^1(\R^d)\) such that
\[
 \widehat u=su,\qquad su(0)<0,\qquad \norm{u-f}_1<\gamma,
\]
and, for some \(c>0\),
\begin{equation}\label{eq:tail}
 u(x)\ge c(1+|x|)^{-d-1}\qquad (|x|\ge L).
\end{equation}
\end{lemma}

\begin{proof}[Proof of Proposition~\ref{prop:approx}]
We first convolve the function given by Lemma~\ref{lem:tail}
in space to obtain compact Fourier support. We then convolve its
Fourier transform in frequency to make it smooth. We choose the
kernels so that each convolution acts by multiplication by a
nonnegative function in the other variable. The key point is to
show that the first convolution preserves positivity on \(|x|\ge R\).
We defer this estimate to the end of the proof. For the standard
properties of Fourier transforms and approximate identities, we
refer to \cite[Chap.~8]{Folland}.

Choose \(L\) with \(r(f)<L<R\) and apply Lemma~\ref{lem:tail}
with \(\gamma=\varepsilon/6\). Since \(\widehat u=su\) and
\(\widehat f=sf\), we have
\[
 \norm{u-f}_1+\norm{\widehat u-\widehat f}_1
 =2\norm{u-f}_1<\frac{\varepsilon}{3}.
\]

\medskip
\noindent
\emph{Cutting off the Fourier transform.}
Choose a nonnegative radial function in \(C_c^\infty(\R^d)\)
of integral one supported in \(|\xi|\le1/2\), and let \(\psi\)
be its convolution with itself. Then \(\psi\) is nonnegative
and radial, has integral one, and is supported in \(|\xi|\le1\).
By evenness, \(\psi(0)>0\) and \(\widehat\psi\) is the square of
a real-valued function. In particular, \(0\le\widehat\psi\le1\).

Set
\[
 K(x)=\frac{\widehat\psi(x)}{\psi(0)},\qquad
 K_\delta(x)=\delta^{-d}K(x/\delta)\quad(\delta>0).
\]
Then \(K\) is a nonnegative radial Schwartz function. By Fourier
inversion and the evenness of \(\psi\), we have
\[
 \widehat K(\xi)=\frac{\psi(\xi)}{\psi(0)}.
\]
In particular,
\[
 \int_{\R^d}K(x)\dd x=\widehat K(0)=1,
 \qquad 0\le\widehat K(\xi)\le1.
\]

Define
\[
 V_\delta(x)=(u*K_\delta)(x)
 =\int_{\R^d}u(x-y)K_\delta(y)\dd y.
\]
Since
\[
 \widehat{V_\delta}(\xi)
 =\widehat u(\xi)\widehat K(\delta\xi)
 =su(\xi)\widehat K(\delta\xi),
\]
the Fourier transform of \(V_\delta\) has compact support and
satisfies
\[
 \widehat{V_\delta}(0)=su(0)<0,
\]
as well as
\[
 s\widehat{V_\delta}(\xi)
 =u(\xi)\widehat K(\delta\xi)\ge0
 \qquad (|\xi|\ge L).
\]

The approximate identity property in space and dominated convergence
in frequency give
\[
 \norm{V_\delta-u}_1+\norm{\widehat{V_\delta}-\widehat u}_1
 \longrightarrow0
 \qquad(\delta\downarrow0).
\]
Fourier inversion also gives
\[
 |V_\delta(0)-u(0)|
 \le\norm{\widehat{V_\delta}-\widehat u}_1.
\]
Thus \(sV_\delta(0)<0\) for all sufficiently small \(\delta>0\).

We claim that, for all sufficiently small \(\delta>0\),
\[
             V_\delta(x)>0\qquad (|x|\ge R).
\]
Assuming the claim, choose \(\delta\) sufficiently small that
\(V=V_\delta\) also satisfies
\[
 sV(0)<0,\qquad
 \norm{V-u}_1+\norm{\widehat V-\widehat u}_1
 <\frac{\varepsilon}{3}.
\]

\medskip
\noindent
\emph{Smoothing the Fourier transform.}
For \(0<\tau<R-L\), set
\[
 \phi_\tau(\xi)=\tau^{-d}\psi(\xi/\tau),\qquad
 F_\tau(x)=V(x)\widehat\psi(\tau x).
\]
Since \(\phi_\tau\) is even and
\(\widehat{\phi_\tau}(x)=\widehat\psi(\tau x)\), we have
\[
 \widehat{F_\tau}
 =\widehat V*\phi_\tau\in C_c^\infty(\R^d).
\]
Indeed, \(\widehat V\) is integrable and compactly supported,
and \(\phi_\tau\) is smooth and compactly supported.

We next verify that this smoothing procedure preserves the
required sign conditions. The factor \(\widehat\psi(\tau x)\)
is nonnegative and equals one at the origin. Hence
\[
 sF_\tau(0)=sV(0)<0,\qquad
 F_\tau(x)\ge0\quad (|x|\ge R).
\]
Moreover, if \(|\xi|\ge R\) and \(y\in\supp\phi_\tau\), then
\[
 |\xi-y|\ge|\xi|-|y|\ge R-\tau>L.
\]
Since \(\phi_\tau\ge0\) and \(s\widehat V\ge0\) on
\(|\xi|\ge L\), it follows that
\[
 s\widehat{F_\tau}(\xi)
 =\int_{\R^d}s\widehat V(\xi-y)\phi_\tau(y)\dd y
 \ge0
 \qquad (|\xi|\ge R).
\]

As \(\tau\downarrow0\), the continuity of \(\widehat V\)
and the approximate identity property of \(\phi_\tau\) give
\[
 \widehat{F_\tau}(0)\longrightarrow\widehat V(0)<0.
\]
Furthermore,
\[
 \norm{F_\tau-V}_1+\norm{\widehat{F_\tau}-\widehat V}_1
 \longrightarrow0.
\]
The first term tends to zero by dominated convergence, since
\(0\le\widehat\psi\le1\) and \(\widehat\psi(0)=1\), while
the second tends to zero by the approximate identity property.

Choose \(\tau>0\) sufficiently small that
\[
 \widehat{F_\tau}(0)<0,\qquad
 \norm{F_\tau-V}_1+\norm{\widehat{F_\tau}-\widehat V}_1
 <\frac{\varepsilon}{3},
\]
and set \(F=F_\tau\). Since \(u\) and both kernels are real
and radial, so is \(F\). Fourier inversion gives
\(F\in\Sch(\R^d)\), and \(sF(0)<0\) ensures that \(F\ne0\).
Thus \(F\in\Ac_s(d)\) and
\(\widehat F\in C_c^\infty(\R^d)\), with all the required
sign conditions.

Finally, combining the three approximation estimates by the
triangle inequality, we obtain
\[
 \begin{aligned}
 &\norm{F-f}_1+\norm{\widehat F-\widehat f}_1\\
 &\quad\le
 \norm{F-V}_1+\norm{\widehat F-\widehat V}_1\\
 &\qquad\quad
 +\norm{V-u}_1+\norm{\widehat V-\widehat u}_1\\
 &\qquad\quad
 +\norm{u-f}_1+\norm{\widehat u-\widehat f}_1\\
 &\quad<\frac{\varepsilon}{3}
       +\frac{\varepsilon}{3}
       +\frac{\varepsilon}{3}
 =\varepsilon.
 \end{aligned}
\]
It remains to prove the claim.

\medskip
\noindent
\emph{Proof of the claim.}
Write \(u=u_+-u_-\), where
\(u_\pm(x)=\max\{\pm u(x),0\}\). Our aim is to show that
the contribution of \(u_+\) to the convolution dominates
that of \(u_-\) throughout the region \(|x|\ge R\).
To this end, we estimate both contributions in terms of
the same weight \((1+|x|)^{-d-1}\).

We first establish a lower bound for the positive contribution.
If \(|x|\ge R\) and \(|y|\le R-L\), then
\[
 L\le |x|-|y|\le |x-y|\le |x|+|y|\le2|x|.
\]
It follows from \eqref{eq:tail} that
\[
 u_+(x-y)
 \ge c(1+|x-y|)^{-d-1}
 \ge \frac{c}{2^{d+1}}(1+|x|)^{-d-1}.
\]
Since \(K_\delta\) is nonnegative, we obtain
\[
 \begin{aligned}
 (u_+*K_\delta)(x)
 &\ge \int_{|y|\le R-L}u_+(x-y)K_\delta(y)\dd y\\
 &\ge \frac{c}{2^{d+1}}(1+|x|)^{-d-1}
       \int_{|y|\le R-L}K_\delta(y)\dd y.
 \end{aligned}
\]
Since \(R-L>0\), the last integral tends to one as
\(\delta\downarrow0\).

We next estimate the negative contribution. By
\eqref{eq:tail}, \(u_-\) is supported in \(|y|\le L\).
For such \(y\) and \(|x|\ge R\), we have
\[
 |x-y|\ge |x|-L
 \ge\frac{R-L}{1+R}(1+|x|).
\]
The rapid decay of \(K\) therefore implies that there exists
a constant \(C>0\), independent of \(x,y,\delta\), such that
\[
 \begin{aligned}
 K_\delta(x-y)
 &=\delta^{-d}K\left(\frac{x-y}{\delta}\right)\\
 &\le C\delta^{-d}
       \left(\frac{|x-y|}{\delta}\right)^{-d-1}\\
 &\le C\delta
       \left(\frac{1+R}{R-L}\right)^{d+1}
       (1+|x|)^{-d-1}.
 \end{aligned}
\]
Integrating against \(u_-(y)\) yields
\[
 (u_-*K_\delta)(x)
 \le C\delta\norm{u_-}_1
 \left(\frac{1+R}{R-L}\right)^{d+1}
 (1+|x|)^{-d-1}.
\]

After division by the common weight \((1+|x|)^{-d-1}\),
the lower bound for the positive contribution tends to
\(c/2^{d+1}>0\), whereas the upper bound for the negative
contribution tends to zero. Both bounds are independent of
\(x\). Consequently, for all sufficiently small \(\delta>0\),
\[
 V_\delta(x)
 =(u_+*K_\delta)(x)-(u_-*K_\delta)(x)>0
 \qquad (|x|\ge R).
\]
This proves the claim and completes the proof.
\end{proof}

\section{Proof of Lemma~\ref{lem:tail}}

The main difficulty in establishing \eqref{eq:tail} is that the
given Fourier eigenfunction may vanish at arbitrarily large radii.
To overcome this difficulty, we first average the function over
nearby dilations to obtain a Fourier eigenfunction that is strictly
positive on a distant annulus. We then construct a perturbation
in the same Fourier eigenspace that has the desired strict sign
at the origin and admits a positive polynomial lower bound outside
the prescribed ball, except possibly on that annulus. The strict
positivity of the averaged function on the annulus allows us to
absorb the possible negative contribution of the perturbation.

\begin{proof}[Proof of Lemma~\ref{lem:tail}]
We carry out the construction in two steps. We first obtain the
averaged eigenfunction and then construct the perturbation.
We explain how to combine these two functions to obtain the
desired approximation before verifying the estimates for the
perturbation.

\medskip
\noindent
\emph{Averaging over dilations.}
For \(\eta>0\), define
\[
 G_\eta(x)=\frac{1}{2\eta}\int_{-\eta}^{\eta}
                 e^{dt/2}f(e^t x)\dd t.
\]
The normalization of the integrand ensures that averaging
over the symmetric interval \([-\eta,\eta]\) preserves the
Fourier eigenvalue. Indeed, the Fourier scaling formula gives
\[
 \widehat{e^{dt/2}f(e^t\,\cdot)}(\xi)
 =e^{-dt/2}\widehat f(e^{-t}\xi)
 =s e^{-dt/2}f(e^{-t}\xi).
\]
Moreover,
\[
 \norm{e^{dt/2}f(e^t\,\cdot)}_1
 =e^{-dt/2}\norm{f}_1.
\]
Thus Fubini's theorem and a change of variables yield
\[
 \begin{aligned}
 \widehat{G_\eta}(\xi)
 &=\frac{s}{2\eta}\int_{-\eta}^{\eta}
                   e^{-dt/2}f(e^{-t}\xi)\dd t\\
 &=sG_\eta(\xi).
 \end{aligned}
\]
Since \(f\) is real-valued, continuous, bounded, and radial,
the same is true of \(G_\eta\).

We next observe that
\[
                  \norm{G_\eta-f}_1\longrightarrow0
                  \qquad(\eta\downarrow0).
\]
Indeed, the continuity of dilations in \(L^1(\R^d)\) gives
\[
 \norm{e^{dt/2}f(e^t\,\cdot)-f}_1\longrightarrow0
 \qquad(t\to0).
\]
This follows first for continuous compactly supported functions
by dominated convergence and then for arbitrary \(L^1\) functions
by density and the preceding norm identity. Consequently,
\[
 \norm{G_\eta-f}_1
 \le\frac{1}{2\eta}\int_{-\eta}^{\eta}
       \norm{e^{dt/2}f(e^t\,\cdot)-f}_1\dd t
 \longrightarrow0.
\]

Since \(L>r(f)\), we may now fix \(\eta>0\) sufficiently small
that
\[
 e^\eta r(f)<L,\qquad
 \norm{G_\eta-f}_1<\frac{\gamma}{2}.
\]
The sign conditions on \(f\) then imply
\[
 sG_\eta(0)\le0,\qquad
 G_\eta(x)\ge0\quad (|x|\ge L).
\]
Indeed, if \(|x|\ge L\) and \(|t|\le\eta\), then
\[
 |e^t x|\ge e^{-\eta}L>r(f),
\]
so every integrand in the definition of \(G_\eta(x)\)
is nonnegative.

The key advantage of this averaging procedure is that
\(G_\eta\) is strictly positive on annuli of arbitrarily
large radii. To see this, we first observe that \(f\) takes
strictly positive values at arbitrarily large radii.
Otherwise, the eventual nonnegativity of \(f\) would imply
that \(f\) has compact support. Since \(\widehat f=sf\),
its Fourier transform would also have compact support.
However, the Fourier transform of a compactly supported
integrable function is real analytic and hence cannot vanish
on a nonempty open set unless it vanishes identically.
This would contradict \(f\ne0\).

Let \(T>0\) be any radius at which \(f\) is strictly positive
and for which \(Te^{-\eta/2}\ge L\). We claim that
\[
 G_\eta(x)>0
 \qquad\bigl(Te^{-\eta/2}\le |x|\le Te^{\eta/2}\bigr).
\]
Indeed, for every such \(x\),
\[
 \log\frac{T}{|x|}
 \in\left[-\frac{\eta}{2},\frac{\eta}{2}\right].
\]
At \(t=\log(T/|x|)\), we have \(|e^t x|=T\), so the
integrand defining \(G_\eta(x)\) is strictly positive.
By continuity, it remains strictly positive in a neighborhood
of this value of \(t\). Since the integrand is nonnegative
throughout \([-\eta,\eta]\), the claim follows.

\medskip
\noindent
\emph{Construction of the perturbation.}
We now construct a second Fourier eigenfunction with the
desired strict sign at the origin and a positive polynomial
lower bound on the exterior of the ball of radius \(L\),
except possibly on the annulus identified above.

Let
\[
 p(x)=c_d(1+|x|^2)^{-(d+1)/2},
\]
where \(c_d>0\) is chosen so that
\[
                  \int_{\R^d}p(x)\dd x=1.
\]
Such a normalization is possible since
\((1+|x|^2)^{-(d+1)/2}\) is positive and integrable on
\(\R^d\).

Choose a nonnegative radial function
\(h\in C_c^\infty(\R^d)\) of integral one supported in
the annulus
\[
                  e^{-\eta/3}<|x|<e^{\eta/3},
\]
and set
\[
                         k=p-2h.
\]
The role of \(h\) is to make the integral of \(k\) negative
without affecting its value at the origin or its polynomial
decay at infinity. In particular,
\[
 \widehat k(0)=\int_{\R^d}k(x)\dd x=-1,
 \qquad k(0)=p(0)>0.
\]

For \(T\ge1\), define
\[
 q_T(x)=T^{-d}k(x/T)+s\widehat k(Tx).
\]
This construction combines a dilation of \(k\) with its
signed Fourier transform to produce an eigenfunction with
eigenvalue \(s\).

We claim that, for all sufficiently large \(T\), the function
\(q_T\) is real-valued, continuous, radial, and integrable,
and satisfies
\begin{equation}\label{eq:origin}
 \widehat{q_T}=sq_T,\qquad
 sq_T(0)=sT^{-d}p(0)-1<0.
\end{equation}
Moreover,
\begin{equation}\label{eq:outside}
 q_T(x)\ge\frac{c_d}{2T^d}(1+|x|)^{-d-1}
 \qquad
 \bigl(|x|\ge L,\ x/T\notin\supp h\bigr).
\end{equation}
We postpone the verification of these assertions until the
end of the proof.

\medskip
\noindent
\emph{Combining the two eigenfunctions.}
Assuming the claim, choose \(T\ge1\) sufficiently large that
\eqref{eq:origin} and \eqref{eq:outside} hold,
\(Te^{-\eta/2}\ge L\), and \(f\) is strictly positive
at radius \(T\). Such a choice is possible by the preceding
argument.

Consider the compact set
\[
                 E=\{x\in\R^d:x/T\in\supp h\}.
\]
By the choice of \(h\),
\[
 E\subset
 \{x\in\R^d:Te^{-\eta/3}<|x|<Te^{\eta/3}\}
 \subset
 \{x\in\R^d:Te^{-\eta/2}\le |x|\le Te^{\eta/2}\}.
\]
Thus \(G_\eta\) is strictly positive on \(E\). By continuity
and compactness,
\[
                    m=\min_{x\in E}G_\eta(x)>0.
\]

Choose \(\theta>0\) sufficiently small that
\[
 \theta\sup_{x\in E}|q_T(x)|<\frac{m}{2},
 \qquad
 \theta\norm{q_T}_1<\frac{\gamma}{2},
\]
and define
\[
                         u=G_\eta+\theta q_T.
\]
We verify that \(u\) has all the required properties.

First, \(u\) is real-valued, continuous, radial, and integrable.
Since \(G_\eta\) and \(q_T\) are Fourier eigenfunctions with
the same eigenvalue \(s\), we have
\[
                         \widehat u=su.
\]
Furthermore, \(sG_\eta(0)\le0\) and \eqref{eq:origin} imply
\[
 su(0)=sG_\eta(0)+\theta sq_T(0)<0.
\]
The choices of \(\eta\) and \(\theta\) also give
\[
 \norm{u-f}_1
 \le\norm{G_\eta-f}_1+\theta\norm{q_T}_1
 <\frac{\gamma}{2}+\frac{\gamma}{2}
 =\gamma.
\]

It remains to establish the lower bound \eqref{eq:tail}.
For \(x\in E\), the choice of \(\theta\) yields
\[
 u(x)\ge G_\eta(x)-\theta|q_T(x)|
 \ge\frac{m}{2}.
\]
For \(|x|\ge L\) and \(x\notin E\), we use the
nonnegativity of \(G_\eta\) and \eqref{eq:outside} to obtain
\[
 u(x)\ge\theta q_T(x)
 \ge\frac{\theta c_d}{2T^d}(1+|x|)^{-d-1}.
\]
Combining these two estimates and taking
\[
 c=\min\left\{\frac{m}{2},\frac{\theta c_d}{2T^d}\right\}>0,
\]
we conclude that
\[
 u(x)\ge c(1+|x|)^{-d-1}
 \qquad (|x|\ge L),
\]
as desired.

\medskip
\noindent
\emph{Verification of the properties of the perturbation.}
We finally prove \eqref{eq:origin} and \eqref{eq:outside}.
The key observation is that the Fourier transform of \(k\)
decays sufficiently rapidly for the second term in the
definition of \(q_T\) to be dominated by the first term
outside the dilated support of \(h\).

Indeed, direct differentiation shows that every derivative
of \(p\) of order \(\ell\ge0\) is bounded in absolute value
by a constant multiple of
\[
                         (1+|x|)^{-d-1-\ell}.
\]
Since \(h\) is smooth and compactly supported, all derivatives
of \(k=p-2h\) are integrable. Integrating by parts \(d+1\)
times in a coordinate for which \(|\xi_j|\) is maximal,
and using the boundedness of \(\widehat k\) near the origin,
we obtain
\[
 |\widehat k(\xi)|\le C(1+|\xi|)^{-d-1}
 \qquad(\xi\in\R^d)
\]
for some constant \(C>0\). In particular,
\(\widehat k\in L^1(\R^d)\).

Since \(k\) is real-valued, continuous, radial, and integrable,
the same is true of \(\widehat k\) and hence of \(q_T\).
By the Fourier scaling formula, Fourier inversion, and the
evenness of \(k\),
\[
 \begin{aligned}
 \widehat{q_T}(\xi)
 &=\widehat k(T\xi)+sT^{-d}k(\xi/T)\\
 &=sq_T(\xi).
 \end{aligned}
\]
Moreover,
\[
 sq_T(0)
 =sT^{-d}k(0)+\widehat k(0)
 =sT^{-d}p(0)-1<0
\]
for all sufficiently large \(T\). This proves
\eqref{eq:origin}.

To prove \eqref{eq:outside}, let \(|x|\ge L\) and
\(x/T\notin\supp h\). Since \(h(x/T)=0\) and \(T\ge1\),
we have
\[
 \begin{aligned}
 T^{-d}k(x/T)
 &=T^{-d}p(x/T)\\
 &=c_dT^{-d}
   \left(1+\frac{|x|^2}{T^2}\right)^{-(d+1)/2}\\
 &\ge c_dT^{-d}(1+|x|)^{-d-1}.
 \end{aligned}
\]
On the other hand, since \(L>0\) and \(|x|\ge L\),
\[
 |x|\ge\frac{L}{1+L}(1+|x|).
\]
The decay estimate for \(\widehat k\) therefore gives
\[
 \begin{aligned}
 |\widehat k(Tx)|
 &\le C(1+T|x|)^{-d-1}\\
 &\le CT^{-d-1}|x|^{-d-1}\\
 &\le C\left(\frac{1+L}{L}\right)^{d+1}
          T^{-d-1}(1+|x|)^{-d-1}.
 \end{aligned}
\]
Consequently,
\[
 q_T(x)\ge
 T^{-d}\left[
 c_d-\frac{C}{T}
       \left(\frac{1+L}{L}\right)^{d+1}
 \right](1+|x|)^{-d-1}.
\]
For all sufficiently large \(T\), the expression in brackets
is at least \(c_d/2\), independently of \(x\). This proves
\eqref{eq:outside} and completes the proof of the lemma.
\end{proof}

\section*{Declaration of AI use}

This work was developed through multiple rounds of interaction
between the authors and ChatGPT (OpenAI). The authors have
carefully reviewed the entire manuscript, verified all mathematical
statements and proofs, and made the necessary revisions. They
take full responsibility for the accuracy, correctness, and
integrity of the work.

\Addresses

\begin{thebibliography}{9}
\bibitem{BCK}
J.~Bourgain, L.~Clozel, and J.-P.~Kahane,
\emph{Principe d'Heisenberg et fonctions positives},
Ann. Inst. Fourier (Grenoble) \textbf{60} (2010), no.~4, 1215--1232.
\href{https://doi.org/10.5802/aif.2552}{doi:10.5802/aif.2552}.

\bibitem{CG}
H.~Cohn and F.~Gon\c{c}alves,
\emph{An optimal uncertainty principle in twelve dimensions via modular forms},
Invent. Math. \textbf{217} (2019), no.~3, 799--831.
\href{https://doi.org/10.1007/s00222-019-00875-4}{doi:10.1007/s00222-019-00875-4}.

\bibitem{Edwin}
R.~Edwin, \emph{Fourier inequalities and sign uncertainty},
\href{https://arxiv.org/abs/2505.15994v1}{arXiv:2505.15994v1} (2025).

\bibitem{Folland}
G.~B.~Folland, \emph{Real Analysis: Modern Techniques and Their Applications},
2nd ed., Wiley, New York, 1999.

\bibitem{GOR}
F.~Gon\c{c}alves, D.~Oliveira e Silva, and J.~P.~G.~Ramos,
\emph{On regularity and mass concentration phenomena for the sign
uncertainty principle}, J. Geom. Anal. \textbf{31} (2021), no.~6, 6080--6101.
\href{https://doi.org/10.1007/s12220-020-00519-7}{doi:10.1007/s12220-020-00519-7}.
References to the theorem and conjecture numbers follow
\href{https://arxiv.org/abs/2003.10765v2}{arXiv:2003.10765v2}.

\bibitem{OpenAI}
OpenAI,
\emph{A sharp Fourier certificate for planar circle packing},
preprint, September~23, 2026.
\href{https://github.com/openai/math/blob/main/preprints/A-sharp-Fourier-certificate-for-planar-circle-packing-September-23-2026/paper.pdf}{Available online}.


\bibitem{OpenAIAsymptotics}
OpenAI,
\emph{Ten Advances in Mathematics and Theoretical Computer Science},
Chapter~1, Exponential Growth Rate of the Cohn--Elkies
Sphere Packing Linear Program,
preprint, August 2026, pp.~1--26.
\href{https://cdn.openai.com/pdf/ten-proofs-oai.pdf}
{Available online}.
\end{thebibliography}
\end{document}